\documentclass{amsart}
\usepackage{amsfonts}
\usepackage{amsmath,amscd}
\usepackage{amssymb}
\usepackage{amsthm}
\usepackage{newlfont}
\usepackage{graphicx}
\usepackage[all]{xy}
\usepackage[usenames]{color}
\usepackage{comment}

\long\def\alert#1{\parindent2em\smallskip\hbox to\hsize
{\hskip\parindent\vrule
\vbox{\advance\hsize-2\parindent\hrule\smallskip\parindent.4\parindent
\narrower\noindent#1\smallskip\hrule}\vrule\hfill}\smallskip\parindent0pt}
 \newtheorem{thm}{Theorem}[section]
\newtheorem{cor}[thm]{Corollary}
 \newtheorem{lem}[thm]{Lemma}
 \newtheorem{prop}[thm]{Proposition}
\theoremstyle{definition}
 \newtheorem{defn}[thm]{Definition}
\theoremstyle{remark}

 \theoremstyle{definition}
 
 \numberwithin{equation}{section}
\newtheorem*{Theorem A}{\textbf{Theorem A}}
\newtheorem*{Corollary E}{\textbf{Corollary E}}
\newtheorem*{Corollary F}{\textbf{Corollary F}}
\newtheorem*{Theorem B}{\textbf{Theorem B}}
\newtheorem*{Theorem C}{\textbf{Theorem C}}
\newtheorem*{Corollary D}{\textbf{Corollary D}}
\newtheorem*{p a}{\textbf{Proof of  Theorem A}}
\newtheorem*{p b}{\textbf{Proof of Theorem B}}
\newtheorem*{p c}{\textbf{Proof of  Theorem C}}
\newtheorem*{p d}{\textbf{Proof of  Corollary D}}
\newtheorem*{p e}{\textbf{Proof of  Corollary E}}
\begin{document}

%
\title[Baer's Theorem and Section $p$-Rank ]{Baer's Theorem and Section $p$-Rank}
\author{Yasaman Taghavi, Saeed Kayvanfar, Azam Kaheni}

\keywords{Generalized radical group, Baer's theorem, Finite rank, Section $p$-rank}

\begin{abstract}
Let $ p $ be a prime number and $ G $ be a locally generalized radical group  such that the quotient $ G/Z_{n}(G) $ has finite section $ p $-rank $ r. $ In 2015, Dixon {\it et al.} proved that the section $ p $-rank of $ \gamma_{n+1}(G) $ is also bounded above by a function of $n$ and $r.$  In this paper, we first improve Dixon's bound. Then, we present a generalization of this bound  for groups $G$ for which $A/Inn(G)$ has finite special rank, where $A$ is a subgroup of $Aut(G).$  Finally, we provide an explicit bound for section $ p $-rank of $ \gamma_{n+1}(G,A). $

\end{abstract}

\maketitle

\textit{2020 MSC: } 20F14; 20F19, 20F99

\maketitle
\section{Introduction and Preliminaries}

For a group $G,$ the lower and upper central series are denoted by  $\gamma_{k+1}(G)$ and  $Z_k(G)$  respectively, and are defined inductively as $\gamma_{k+1}(G)=[\gamma_{k}(G),G]$ and  $Z_k(G)/Z_{k-1}(G)=Z(G/Z_{k-1}(G)).$  It is known that $\gamma_{k+1}(G)$ is trivial whenever $Z_k(G)=G.$   A significant generalization of this result was established by Baer \cite{1},  who proved that $\gamma_{k+1}(G)$ is finite if $G/Z_k(G)$  is finite. This result was further extended by Otal and Peña \cite{otal 1} for the class of Chernikov groups, a subclass of groups of finite (special) rank.  A group $G$ is said to have finite rank, denoted by $r(G) =r,$ if every finitely generated subgroup of $G$ can be generated by at most $r$ elements, and there exists a subgroup exactely generated by $r$-elements. \par
 Additionally, if finitely generated subgroups of group $G$ has an ascending series such that every factor is either locally finite or locally nilpotent, then $G$ is called locally generalized radical. It is worth noting the classes of locally soluble groups and locally finite groups are contained in the class of locally generalized radical groups. Kurdachenko and Otal \cite{kurdachenko 1} extended Baer's result by showing that if $G$ is a locally generalized radical group and $G/Z_k(G)$ is of finite rank, then $\gamma_{k+1}(G)$ also has finite rank. This provided a broad generalization of Baer's result. Readers wishing to explore Baer’s theorem in greater depth should consult  \cite{SK}.\par
 The section $p$-rank is another important numerical invariant of a group.  For a prime $p,$ a group $G$ is said to have finite section $p$-rank, denoted $r_p(G) =r,$ if the order of every elementary abelian $p$-section $A/B$ of $G$ is at most $p^r$ and $ r $ is the smallest integer for which this property holds.  If the order of every elementary abelian $p$-sections of $G$ are unbounded, then $G$ is said to have infinite section $p$-rank. If $G$ has no elementary abelian $p$-sections, we define $r_p(G) =0.$ Note that  if a group $G$ has finite rank $r,$ then $G$ has finite section $p$-rank for every prime $p$ and $r_p(G)\leq r.$ Thus, the concept of section $p$-rank generalizes the concept of rank.  Additionally, the property of having finite section $p$-rank is preserved under taking subgroups, quotient groups and extensions.\par 
 Recall that a group $ G $ has finite $0$-rank, denoted $ r_{0}(G)=k ,$  if $ G $ has an ascending series whose factors are either infinite cyclic or periodic, and the number of infinite cyclic factors is $k. $ \par 

Ballester-Bolinches {\it et al.} \cite{2} proved that if the section $p$-rank of the central factor of a locally generalized radical group is bounded, then  the section $p$-rank of its derived subgroup is also bounded. They also provided an explicit expression for this bound, as follows:

\begin{thm}\cite[Theorem A]{2}\label{4}
There exists a function $\lambda_{2}(G)$ such that if $G$ is a locally generalized radical group and $C$ is a central subgroup such that $G/C$ has section $p$-rank $ r $, then 
$$ r_{p}(\gamma_{2}(G))\leq \lambda_{2}(r)=3r \rho(r)^{2r+2}(\rho(r)!)+\frac{5r^{3}+12r^{2}+r}{2}+2r^{2} \iota(\log_{2}r), $$
where $\rho$ denotes a function with values in the set of natural numbers. 
\end{thm}
Dixon {\it et al.} \cite{3} generalized the Theorem \ref{4} as follows:
\begin{thm}\cite[Theorem A]{3}\label{3}
Let $G$ be a locally generalized radical group and let $p$ be a prime. Suppose that $ G/Z_{n}(G) $has finite section $p$-rank at most $r$. Then $\gamma_{n+1}(G)$ has finite section $p$-rank. Moreover, there exists a function $\tau(r, n)$ such that 
$$ r_{p}(\gamma_{n+1}(G))\leq \tau(r, n)=\lambda_{2}(\tau(r,n-1))+\theta_{4}(r,\tau(r,n-1)) $$
where $\theta_{4}$ bounds $r([A,G]),$ whenever $A$ is abelian.
\end{thm}

In this paper, Theorems \ref{4} and \ref{3} are enhanced by providing sharper bounds for section $p$-rank of $ \gamma_{n+1}(G).$ Notably, the bound presented in this work is significantly sharper than the existing ones. Specifically, the difference between these bounds is expressed as an exponential function in terms of the sectional $p$-rank.  \par
Let $Inn(G)$ be the group of inner automorphisms of $G$ and let $A$ be a subgroup of  $Aut(G)$  (the set of all automorphisms of $G$) that contains $Inn(G).$ Dixon \textit{et al.} \cite{5} demonstrated that $\gamma_{m+1}(G, A)$ is finite if both $G/Z_m(G, A)$ and $A/Inn(G)$ are finite, whenever $zl(G, A) = m.$ This result motivated us to further explore the case when $A/Inn(G)$ has finite special rank. The outcome of this investigation is presented in our final main theorem.

Throughout this paper, we assume that
\begin{eqnarray*}
\chi_{n+1}(l)=\frac{1}{n+1}\sum_{m|n+1}\mu(m)l^{\frac{n+1}{m}},
\end{eqnarray*}
where $ \mu(m) $ is the Mobious function, and is defined as
\[
\mu(m)=
\begin{cases}
1& {\text {if}}~ m=1,\\
0 & {\text {if}}~ m=p_{1}^{r_{1}} \ldots p_{s}^{r_{s}} ~\exists r_{i}> 1,\\
(-1)^{s} & {\text {if}}~ m=p_{1} \ldots p_{s}.
\end{cases}
\]

Taghavi and Kayvanfar \cite{9} established an upper bound for the special rank of $ \gamma_{n+1}(G,A) $ in terms of  $A$-nilpotency class of $G,$ as follows:
\begin{thm}\cite[Theorem 13]{9}\label{Theorem 13}
Let $ G $ be an $ A $-nilpotent group such that $ G/Z_{n}(G,A) $ is of class $ c $ and has special rank $ r. $ If $ A/Inn(G) $ has special rank $ d, $ then
\begin{center}
$ r(\gamma_{n+1}(G,A))\leq \chi_{n+1}(r+d)-\chi_{n+1}(d)+[\log_{2}c] (r+d)^{n}r. $
\end{center}
\end{thm}
\section{Bounds on the section $p$-rank of terms in the lower central series}

Ballester-Bolinches \textit{et al.} \cite{2} explored the relationships between special rank and sectional rank. Additionally, they developed properties of groups whose central factor groups have finite section $p$-rank. Building upon their results and methods, we aim to improve Theorem~\ref{4} and Theorem~\ref{3}.

\subsection{Bound on the section $p$-rank of $\gamma_{2}(G)$}
In this section, we aim to establish a sharper bound for section $p$-rank of $\gamma_{2}(G),$ when $G$ is a locally generalized radical group.\par 

The next result is a generalization of \cite[Corollary 3.4]{2}. 

\begin{lem}\label{1.2}
Let $G$ be a group such that $G/Z(G)$ is locally finite with section $p$-rank $r$. Then, $\gamma_2(G)$ has finite sectional $p$-rank, and $$ r_{p}(\gamma_{2}(G))\leq \lambda (r)=(r(3r+1)/2)+r^{2}\iota(\log_{2}r). $$
\end{lem}

\begin{proof}
Let $ \frac{G}{Z(G)} $ be a locally finite group with section $ p $-rank $ r. $ Then, according to  \cite[page~135]{5} there exists a group $ H $ such that $ \frac{G}{Z(G)}\cong \frac{H}{Z(H)}, \gamma_{2}(G)\cong \gamma_{2}(H) $ and $ Z(H)\leq \gamma_{2}(H) $. It is known that  $\gamma_{2}(H) $ is locally finite and hence $ H $ must also be locally finite due to the condition  $Z(H)\leq \gamma_{2}(H).$ Consequently, $H$ is torsion, and the result follows from \cite[Corollary 3.4]{2}.

\end{proof}
The next result, proved by Ballester-Bolinches {\it et al.} \cite{2}, play a crucial role in our investigation.
\begin{lem}\cite[Theorem 2.15]{2}\label{Theorem 2.15}
Let $p$ be a prime number and let $G$ be a locally generalized radical group of finite section $p$-rank. Suppose that $ Tor(G)=<1>$. Then $G$ has normal subgroups $L$ and $V$ such that $G/V$ is finite, $L \subseteq V, V/L $ is a free abelian group, and $L$ is a torsion-free nilpotent group. Moreover, $r_0(L) \leq r_p(G), r_0(V/L) \leq r_p(G),$ and there exists a function $f_1$ such that $|G/V|\leq f_1(r_p(G)).$
\end{lem}

Now, we are ready to present the first main result.
 \begin{Theorem A}
Let $ G $ be a locally generalized radical group, and let $ p $ be a prime. If $ G/Z(G) $ has finite section $ p $-rank $ r, $ then $ \gamma_{2}(G) $ has finite section $ p $-rank, and its section $ p $-rank is bounded above by the function $\eta_{1}(r),$ where
\begin{center}
$ \eta_{1}(r)=\frac{13}{2}r^{2}+\frac{5}{2}r^{3}+[\log_{2}r]r^{2}+2r^{2} \lceil \log_{2}r\rceil+r .$
\end{center}
\end{Theorem A}
\begin{proof}
Following the method used in the proof of \cite[proposition 3.15]{2} we obtain the result. By  Lemma \ref{Theorem 2.15}, there exist normal subgroups $ T\leq L\leq V $ of $G$ such that $ T/Z(G)=Tor(G/Z(G)) $ is locally finite, $ L/T $ is a torsion free nilpotent group with $ r_{0}(L/T)\leq r_{p}(G/Z(G)) $, $V/L$ is a free abelian group with $ r_{0}(V/L)\leq r_{p}(G/Z(G)) $ and $ G/V $ is finite.  As a result, Lemma \ref{1.2} implies $ r_{p}(\gamma_{2}(T))\leq \lambda (r) $. \par 
 Let $\bar{X}$ denote the image of $X$  modulo $\gamma_{2}(T),$ and let
$\bar{Q_{1}}Z(\bar{L})/Z(\bar{L}) $ be a Hall $ p' $-subgroup of $\bar{T}Z(\bar{L})/Z(\bar{L}).$ Then by \cite[Proposition 3.2]{2}, the commutator subgroup $ [\bar{Q_{1}}, \bar{L}] $ is a $ p' $-group. Consequently, $ r_{p}([Q_{1},L])=r_{p}(\gamma_{2}(T)) .$ Let $D=[Q_{1},L]\gamma_{2}(T),$ $E=L/D$ and $F=T/D.$ Since $E/F$ is of special rank at most $ r $ by \cite[Theorem 2.10]{2},  then so is
$E/C_{E}(F).$
 On the other hand, \cite[Theorem 2.10]{2} implies that $FZ(E)/Z(E),$
is a $ p $-group of special rank at most $ r. $ Hence by \cite[Corollary 3.9]{2} we have 
$ r([F,E])\leq r^{2}, $
and then, $ r_{p}([T,L])\leq \lambda (r)+r^{2} $. Since $T/[T,L]\subseteq Z(L/[T,L]) $, we conclude that $(L/[T,L])/Z(L/[T,L]) $ is a nilpotent group of class at most $r$ and special rank at most $ r $ by  \cite[Theorem 2.10]{2} and \cite[Corollary 2.6]{2}. Therefore $ r(\gamma_{2}(L)/[T,L])\leq \chi_{2}(r)+[\log_{2}r] r^{2} ,$ using  Theorem \ref{Theorem 13}.\par 
 If $\bar{X}$ denotes the image of $X$ modulo $\gamma_{2}(L),$ $\bar{L}Z(\bar{V})/Z(\bar{V})$ is of section $ p $-rank at most $ r,$ and 
 $ \bar{Q_{2}}Z(\bar{V})/Z(\bar{V})$ is a Hall $ p' $-subgroup of 
$ Tor( \bar{L}Z(\bar{V})/Z(\bar{V})), $
then $ r_{p}([Q_{2},V])=r_{p}(\gamma_{2}(L)) $ by \cite[Proposition 3.2]{2}. Now, \cite[Theorem 2.10]{2} shows 
$ \bar{L}Z(\bar{V})/\bar{Q_{2}}Z(\bar{V}) ,$
has finite special rank at most $ r, $ then $EZ(F)/Z(F)$ is too, whenever, $D= [Q_{2},V]\gamma_{2}(L), E=L/D $ and $F=V/D.$  On the other hand, $F/C_F(E)$ is also of special rank at most $ r ,$ since  $  r(F/E)\leq r. $ 
Hence \cite[Corollary 3.9]{2} implies that $r([E,F]) \leq r^{2}.$
Now, using  Theorem \ref{Theorem 13} for $ (V/[L,V])/Z(V/[L,V]), $  one can see that $ r(\gamma_{2}(V)/[L,V])\leq \chi_{2}(r) $. Consequently 
$$  r_{p}(\gamma_{2}(V))\leq \chi_{2}(r)+r^{2}+\chi_{2}(r)+[\log_{2}r] r^{2}+\lambda (r)+r^{2}. $$
Again, let $\bar{X}$ denote the image of $X$  modulo $\gamma_{2}(V),$ and let  $\bar{Q_{3}}Z(\bar{G})/Z(\bar{G})$ be a Hall $ p' $-subgroup of 
$ Tor(\bar{V}Z(\bar{G})/Z(\bar{G})). $
Then $ r_{p}([Q_{3},G])=r_{p}(\gamma_{2}(V)) $ by \cite[Corollary 3.9]{2} Note that\\
$ (V/\gamma_{2}(V))Z(G/\gamma_{2}(V))/(Q_{3}/\gamma_{2}(V))Z(G/\gamma_{2}(V)) $ is an abelian group with a trivial Sylow $ p' $-subgroup. Therefore, it has special rank at most $ r, $ using \cite[Theorem 2.10]{2}. Hence, there exists a subgroup 
$$ \frac{M}{[Q_{3},G]\gamma_{2}(V)}\subseteq \frac{V}{[Q_{3},G]\gamma_{2}(V)}\cap Z(\frac{G}{[Q_{3},G]\gamma_{2}(V)}), $$ such that $(V/[Q_{3},G]\gamma_{2}(V))/(M/[Q_{3},G]\gamma_{2}(V))$ has trivial Sylow $p'$-subgroup and special rank $r$. Now,  let $D=[Q_{3},G]\gamma_{2}(V), E=G/D, F=V/D, I=M/D$ and $J=F/I.$ We claim that every abelian $ q $-subgroup of $E/C_E(F)$
has section $ q $-rank at most $ r $. Assume that $s_{1}$ and $s_{2}$ are non-negative integers such that
$ r_{p}(Tor(J))=s_{1}$and $ r_{0}(J/(Tor(J))=s_{2}. $
Then for every abelian $q$-subgroup of $ E/F $ say $ H/F, $  we have
 $ r(H/C_H(F))\leq s_1+s_2,$  by \cite[Corollary 3.12]{2}.

Note that, each elementary abelian $ p $-section of $D/I $ has order at most $ p^{s_{1}+s_{2}} ,$ by \cite[Corollary 2.7]{2}. Thus,  $ s_{1}+s_{2}\leq r_{p}(G/Z(G))=r .$ Therefore the claim is proved.\par  Furthermore  \cite[Lemma 1.2]{3} implies that $E/C_E(F),$
has special rank at most $ r(5r+1)/2+1 $. Therefore $ [F, E] $ is of special rank $r( r(5r+1)/2+1) $ by \cite[Corollary 3.9]{3}. Since $ (G/[V,G])/Z(G/[V,G]) $ has section $ p $-rank $ r $, by Lemma~\ref{1.2} we will have
\begin{align*}
 r_{p}(\gamma_{2}(G))\leq  &\chi_{2}(r)+r^{2}+\chi_{2}(r)+[\log_{2}r] r^{2}+\lambda (r)+r^{2}+r(\frac{r(5r+1)}{2}+1)+\lambda (r)\\
 = & \frac{13}{2}r^{2}+\frac{5}{2}r^{3}+[\log_{2}r]r^{2}+2r^{2} \lceil \log_{2}r \rceil+r,
\end{align*}
as desired.
\end{proof}
Note that, if $G=V,$ then by the proof of Theorems A 1 and \ref{4}, one can achieve the following upper bounds:
$$ \eta'(r)=\frac{9r^{2}-r}{2}+r^{2} \iota(\log_{2}r)+[\log_{2}r]r^{2} ~\textit{and}~ \ \ \lambda'_{2}(r)=\frac{9r^{2}-2r}{2}+r^{2} \iota(\log_{2}r)+\frac{3}{2}r^{3}, $$ 
respectively. 
\begin{prop}\label{2.11}
With the above notations and assumptions we will have
\begin{enumerate}
\item[(i)] If $ \rho(r)=1 $, then $ \lambda'_{2}(r)-\eta'_{1}(r)\geq \frac{r^{3}}{2}-\frac{r}{2}\geq 0 $.
\item[(ii)] If $ \rho(r)\geq 2 $, then $ \lambda_{2}(r)-\eta_{1}(r)\geq 3r(2)^{2r+3}-\frac{(r^{2}+r)}{2}> 0 $.\\
Hence the bound obtained in Theorem A  is sharper than the bound obtained in Theorem \ref{4}.
\end{enumerate}
\end{prop}
\begin{proof}
If $ \rho(r)=1 $, then $G=V$ and 
\begin{align*}
\lambda'_{2}(r)-\eta'_{1}(r)&\geq \frac{9r^{2}-2r}{2}+r^{2} \iota(\log_{2}r)+\frac{3}{2}r^{3}
-(\frac{9r^{2}-r}{2}+r^{2} \iota(\log_{2}r)+[\log_{2}r]r^{2})\\
&\geq \frac{r^{3}}{2}-\frac{r}{2}.
\end{align*}
Let $ \rho(r)\geq 2 $, then $3r \rho(r)^{2r+2}(\rho(r)!) \geq 3r(2)^{2r+3}$ and therefore, 
\begin{center}
$ \lambda_{2}(r)-\eta_{1}(r)\geq 3r(2)^{2r+3}-\frac{(r^{2}+r)}{2}.$
\end{center}
Put $f(r) =3r(2)^{2r+3}-\frac{(r^{2}+r)}{2}.$
Now since $ f $ is an increasing function and  $ f(1)>0, $ the proof is completed.
\end{proof}
\subsection{Bound on the section $p$-rank of $\gamma_{n+1}(G)$}
Here, we aim to improve Theorem~\ref{3}. In the following, we state and prove some necessary results.
\begin{lem}\label{2.12}
Let $ H $ be an abelian normal subgroup of $ G $ and $ x\in G $ be an arbitrary element. Then $$ [h,x^{t}]=[h,x]^{\binom{t}{1}}[h,x,x]^{\binom{t}{2}} \cdots [h,_{t-1}x]^{\binom{t}{t-1}} [h,_{t}x]^{\binom{t}{t}}, $$ for each $h\in H $and $t\in \mathbb{N}$
\end{lem}
\begin{proof}
The proof is straightforward and follows by induction on $t.$
\end{proof}
\begin{prop}\label{2.1}
Let $ H $ be an abelian normal subgroup of $ G ,$ and let $ G/C_G (H) $ be a torsion group. If the order of $ xC_G (H) $ is $t,$ then for every $ c\in H\cap Z_{n}(G) ,$  we have $ [c,_{n-i}x]^{t^{i}}=1 $ whenever  $ 1\leq i\leq n-1. $
\end{prop}
\begin{proof}
We use induction on $ i .$ If $ i=1, $ then $ [c,_{n-1}x]^{t}=[c,_{n-2}x,x^{t}]=1 $. Assume that the result holds for $ i<k $. Then by Lemma~\ref{2.12} $$ [c,_{n-k}x]^{\binom{t}{1}}[c,_{n-k+1}x]^{\binom{t}{2}} \cdots [c,_{n-k+t-1}x]^{\binom{t}{t-1}} [c,_{n-k+t}x]^{\binom{t}{t}}=[c,_{n-k-1}x,x^{t}]. $$ Since for each $ 1\leq i\leq k-1 $, $ [c,_{n-i}x]^{t^{i}}=1$, so we have $ [c,_{n-k-1}x,x^{t}]^{t^{k-1}}=[c,_{n-k-1}x,x]^{t^k}=1 $, as required.
\end{proof}
Using Proposition \ref{2.1} and following the method applied in \cite[Lemma 3.10 and 3.11]{2}, one can obtain the following results.
\begin{lem}\label{1}
Let $ H $ be an abelian normal $ p $-subgroup of $ G $ such that $ G/C_{G}(H) $ is a torsion abelian $ p' $-group. If $ C $ is a subgroup of $ H\cap Z_{n}(G) $ such that $ H/C $ has finite section $ p $-rank $ r $, then $ G/C_{G}(H) $ is finite and $ r(G/C_{G}(H))\leq r $.
\end{lem}
\begin{lem}\label{2}
Let $ H $ be an abelian torsion free normal subgroup of $ G $ such that $ G/C_{G}(H) $ is a torsion abelian group. If $ C $ is a subgroup of $ H\cap Z_{n}(G) $ such that $ H/C $ has finite $ 0 $-rank $ r $, then $ G/C_{G}(H) $ is finite and $ r(G/C_{G}(H))\leq r $.
\end{lem}
The next result is obtained by using Lemmas~\ref{1} and~\ref{2} and  the method used in the proof of \cite[Corollary 3.12]{2}.
\begin{cor}\label{2.7}
Let $ H $ be an abelian normal subgroup of $ G $. Suppose that $ C $ is a subgroup of $ H\cap Z_{n}(G) $ such that $ Tor(H/C) $ is a $ p $-subgroup of finite $ p $-section rank $ s $ and $ (H/C)/Tor(H/C) $ is of $ 0 $-rank $ r $. If $ G/H $ is a $ p' $-torsion abelian subgroup, then $ G/C_{G}(H) $ is finite and $ r(G/C_{G}(H))\leq s+r $.
\end{cor}

\begin{thm}
 Suppose that $ H $ is an abelian normal subgroup of $ G $ such that $ H/(Z_{n}(G)\cap H) $ is of special rank at most $ r .$ If $ G/C_{G}(H) $ be a group of special rank $ k, $ then $ r([H,_{n}G])\leq k^{n}r.$ \label{3.3}
\end{thm}
\begin{proof}
Let $ N $ be a finitely generated subgroup of $ [H,_{n}G] $, then without loss of generality we can assume that $ N=\langle [y_{1},x_{1},\ldots ,x_{n}] ,\ldots , [y_{l},x_{n(l-1)+1},\ldots ,x_{nl}] \rangle $ in which $ y_{1}, \ldots, y_{l}\in H $ and $ x_{1}, \ldots, x_{nl}\in G $. Since $ r(G/C_{G}(H))\leq k $, so the subgroup $ G_{1}/C_{G}(H)=\langle  x_{1}C_{G}(H),\ldots ,x_{nl}C_{G}(H) \rangle $ can be generated by $ k_{1}\leq k $. Therefore the function
\begin{align*}
\alpha:\prod _{i=1}^{k_{1}^{n}}\frac{HZ_{n}(G)}{Z_{n}(G)}&\longrightarrow [H,_{n}G] \\
\lbrace h_{i}Z_{n}(G)\rbrace_{1\leq i\leq k_{1}^{n}}&\longmapsto \prod_{i=1}^{k_{1}^{n}}[h_{i},g_{i_{1}},\ldots ,g_{i_{n}}]
\end{align*}
is a homomorphism, in which $ g_{i_{j}}C_{G}(H)\in \lbrace g_{1}C_{G}(H), \ldots, g_{k_{1}}C_{G}(H)\rbrace $ and $\lbrace g_{1}C_{G}(H), \ldots, g_{k_{1}}C_{G}(H)\rbrace$ is a generating set for $ G_{1}/C_{G}(H) $. Clearly $ N\subseteq Im(\alpha) $ and $ r(N)\leq k_{1}^{n}r\leq k^{n}r $, as required.
\end{proof}
We are now ready to prove the second main result.
\begin{Theorem B}
Let $ G $ be a locally generalized radical group and let $ p $ be a prime. If $ G/Z_{n}(G) $ has finite section $ p $-rank $ r, $ then $ \gamma_{n+1}(G) $ has finite section $ p $-rank and its section $ p $-rank is bounded above by the following function:
\begin{center}
$r_{p}(\gamma_{n+1}(G)) \leq  \eta_{n}(r)$
\end{center}
in which   
$$ \eta_{n}(r)=\chi_{n+1}(r)+[\log_{2}(n-1)]r^{n+1}+r(\frac{r(5r+3)}{2}+1)^{n}+
 \frac{13}{2}r^{2}+\frac{5}{2}r^{3}+[\log_{2}r]r^{2}+2r^{2} \lceil \log_{2}r\rceil+r,$$
 $n>1$ and $ \lceil l\rceil $ denotes the smallest integer not less than $ l.$ 
\end{Theorem B}

\begin{proof}
Since $ r_{p}(G/Z_{n}(G))=r $, so Theorem A  implies
\begin{center}
$ r_{p}(\gamma_{2}(\gamma_{n}(G)))\leq \frac{13}{2}r^{2}+\frac{5}{2}r^{3}+[\log_{2}r]r^{2}+2r^{2} \lceil \log_{2}r \rceil+r .$
\end{center}
 Suppose that, $\bar{G}= \frac{G}{\gamma_{2}(\gamma_{n}(G))},$  $D=Z_{n}(\bar{G}), E=Z_{n}(\bar{G})\gamma_{n}(\bar{G}) , F= Q/\gamma_{2}(\gamma_{n}(G))$ and $ T_{1}=Tor(E/D) . $ If $FD/D$ is a Hall $ p' $-subgroup of $ T_{1} $, then  $[F,_n \bar{G}]$ is a $ p' $-subgroup, by \cite[Corollary 3.9]{2} Thus $ r_{p}([Q,_{n}G])=r_{p}(\gamma_{2}(\gamma_{n}(G)) .$ Then $E/FD$
has special rank $r$ by \cite[Theorem 2.10]{2}.  If  $\bar{X}$ denotes the image of $X$  modulo $[Q,_{n}G]\gamma_{2}(\gamma_{n}(G)),$ then
 there exists a subgroup 
$$ \bar{M}\subseteq \overline{\gamma_{n}(G)}\cap Z_{n}(\bar{G})$$
such that $ I=\overline{\gamma_{n}(G)}/\bar{M} $ has trivial Sylow $p'$-subgroup and special rank $r.$
Assume that 
$$ G_{1}=\bar{G}/C_{\bar{G}}(\overline{\gamma_{n}(G)}), $$ 
$ T_{2} $ is a Hall $ p' $-subgroup of nilpotent group $Tor(G_{1})$
and $T_{3}$ is an abelian $ q $-subgroup of $ T_{2}. $ Let 
$$ r_{p}(Tor(I))=s_{1}, r_{0}(I/Tor(I))=s_{2}. $$
Then $ r(T_{3})\leq s_{1}+s_{2} $ by Corollary~\ref{2.7}. Since  $I$
has special rank at most $ r ,$ it is clear that $ s_{1}+s_{2}\leq r $ by \cite[Corollary 2.7]{2}. Moreover, \cite[Corollary 3.9]{2} implies that the special rank of $ Tor(G_{1}) $ is at most $ r(5r+1)/2 +1 .$ Hence
\begin{eqnarray*}
r(G_1)\leq & r(Tor(G_1))+
r(\frac{G_1}{Tor(G_1)})\\
\leq &\frac{r(5r+1)}{2}+1+r,
\end{eqnarray*}
using \cite[Theorem 2.10]{2}. Consequently,  we will have $$[\overline{\gamma_{n}(G)},_n \bar{G}]\leq r(\frac{r(5r+3)}{2}+1)^{n},$$
  by Theorem \ref{3.3}. As a result,
$$ r_{p}(\gamma_{2n}(G))\leq r(\frac{r(5r+3)}{2}+1)^{n}+\frac{13}{2}r^{2}+\frac{5}{2}r^{3}+[\log_{2}r]r^{2}+2r^{2} \lceil \log_{2}r \rceil+r. $$
Let $ T_{4} $ be a Hall $ p' $-subgroup of $ Tor(G/\gamma_{2n}(G)/Z_{n}(G/\gamma_{2n}(G))) $, then by \cite[Proposition 3.2]{2} we have $ r_{p}([T_{4},_{n}G])=r_{p}(\gamma_{2n}(G)) $. So \cite[Theorem 2.10]{2} shows that  $E/Z_n(E)$
has special rank at most $ r, $  when $E= \frac{G}{[T_{4},_{n}G]\gamma_{2n}(G)}$ and  the result holds by Theorem \ref{Theorem 13}.
\end{proof}
In the following, the bounds derived in Theorem B   and Theorem~\ref{3} are compared.
\begin{prop}
With the notations and assumptions stated in Theorem B  and Theorem~\ref{3},  we will have
\begin{align*}
\tau(r, n)- \eta_{n}(r)> (\frac{5}{2})^{3^{n-1}+1}r^{3^{n}}+(\frac{12}{2})^{2^{n-1}+1}r^{2^{n}}-(nr^{n+1}+r(\frac{r(5r+5)}{2})^{n}+7 r^{3})\geq 0,
\end{align*}
For each $ n\geq 2.$
\end{prop}
\begin{proof}
Assume that $ n\geq 2. $ By induction on $ n, $ one easily checks that
\begin{center}
 $  \frac{5}{2}(\frac{5}{2}r^{3})^{3^{n-1}}+\frac{12}{2}(\frac{12}{2}r^{2})^{2^{n-1}}\leq \lambda_{2}(\tau(r,n-1))=\tau(r, n), $ 
 \end{center}
 even though $\rho(r)=\ldots=\rho(\tau(r,n-1))=1.$ Moreover,
\begin{center}
$ r^{n+1}+(n-1)r^{n+1}+r(\frac{r(5r+5)}{2})^{n}+\frac{9r^{3}}{2}+r^{3}+\frac{3}{2}r^{3}=nr^{n+1}+r(\frac{r(5r+5)}{2})^{n}+7 r^{3}.$
\end{center}
Hence, it suffices to prove that
\begin{align*}
& nr^{n+1}+r(\frac{r(5r+5)}{2})^{n}+7 r^{3}\leq \frac{5}{2}(\frac{5}{2}r^{3})^{3^{n-1}}+\frac{12}{2}(\frac{12}{2}r^{2})^{2^{n-1}}.
\end{align*}
First, observe that
\begin{center}
$ nr^{n+1}+7 r^{3}\leq (n+7)r^{n+1}\leq \frac{12}{2}(\frac{12}{2}r^{2})^{2^{n-1}}.$
\end{center}
 Furthermore,
 \begin{center}
 $ r(\frac{r(5r+5)}{2})^{n}\leq \frac{5}{2}(\frac{5}{2}r^{3})^{3^{n-1}}. $
  \end{center}
Combining these estimates yields the desired inequality.

\end{proof}
\section{Extensions of Ballester-Bolinches' and Dixon's Theorems}
In this section we extend the main results from the previous section to locally generalized radical groups $G$ that have subgroups $A$ of $Aut(G)$ such that $A/Inn(G)$ has finite special rank. The ideas presented in this section are adapted from the work of Dixon. Dixon {\it et al.}\cite{4} indicated that $ \gamma_{m+1}(G,A) $ is finite, if both $ G/Z_{m}(G,A) $ and $ A/Inn(G) $ are finite, when $ zl(G,A)= m. $  \par 
The concepts of upper and lower $A$-central series were defined by Dixon {\it et al.}. The reader is referred to \cite{4} for the definitions and additional properties of these concepts.

\begin{lem}\cite{7}\label{1.9}
Let $ G $ be an arbitrary group and $ Inn(G)\leq A\leq Aut(G). $ Suppose that $ G $ has a series of $ A $-invariant subgroups as follows
\begin{center}
$ 1=Z_{0}\leq Z_{1}\leq \cdots \leq Z_{m}, $
\end{center}
in which $ Z_{i+1}/Z_{i} $ is $ A $-central for each $ 0\leq i\leq m-1 $. Then $ \gamma_{m}(G,A)\leq C_{G}(Z_{m}) $.
\end{lem}
\begin{defn}
A set $ L $ of subgroups of the group $G$ is a local system of $G$ if $G = \bigcup_{S\in L} S$ and if for every pair $S, T\in L$ there is a subgroup $ U\in L $ of $G$ with $S, T\subseteq U$.
\end{defn}
The following statements provide a more concise proof for the final main result.
\begin{prop}\label{2.8}
Let $ G $ be a group with $ A $-invariant subgroup $ C $ such that $ C/(Z_{n}(G,A)\cap C) $ is locally finite, in which $ Inn(G)\leq A\leq Aut(G) $. Then $ [C,_{n}A] $ is locally finite, and $ \pi([C,_{n}A])\subseteq \pi(C/(Z_{n}(G,A)\cap C)) $.
\end{prop}
\begin{proof}
The proof is done by induction on $ n. $  It is known that $ \pi([C,G])\subseteq \pi(C/(Z(G,A)\cap C)) ,$ using \cite[Corollary 3.9]{2} Also, for every isomorphism $ \alpha \in A $ the function
\begin{align*}
d_{\alpha}:\frac{C}{Z(G,A)\cap C}&\longrightarrow \frac{[C,A]}{[C,G]}\\
d_{\alpha}(xZ(G,A))&\longmapsto [x,\alpha][C,G]
\end{align*}
is a homomorphism. So every generator of $ [C,A]/[C,G] $ is a  $ \pi(C/(Z(G,A)\cap C)) $-element and the result is in hand when $ n=1. $ Now let $ C/(Z_{n}(G,A)\cap C) $ be a locally finite group, then by induction hypothesis $ [CZ(G,A)/Z(G,A),_{n-1}A] $ is locally finite and $$ \pi([\frac{CZ(G,A)}{Z(G,A)},_{n-1}A])\subseteq \pi(\frac{C}{Z_{n}(G,A)\cap C}). $$ 
Again by using induction hypothesis for $ A $-invariant subgroup $[C,_{n-1}A]$ of $G,$ we deduce $ \pi([C,_{n}A])\subseteq \pi([C,_{n-1}A]Z(G,A)/Z(G,A)), $ which completes the proof.
\end{proof}
\begin{lem}\label{3.9}
Let $ G/C_{G}(H) $ and $ A/Inn(G) $ be two groups of special rank $ k $ and $ d $ respectively, in which $ H $ is an abelian $ A $-invariant subgroup. If $ H/H\cap Z_{n}(G,A) $ has special rank $ r, $ then $ [H,_{n}A] $ has finite special rank and $ r([H,_{n}A])\leq (k+d)^{n}r.$
\end{lem}
\begin{proof}
Let $ N $ be a finitely generated subgroup of $ [H,_{n}A]. $Then, without loss of generality, we assume that $ N=\langle [g_{1},\alpha_{1},\ldots ,\alpha_{n}] ,\ldots , [g_{l},\alpha_{n(l-1)+1},\ldots ,\alpha_{nl}] \rangle $. Thus, there exist $ d_{1}\leq d $ elements of $A/Inn(G)$ such that
$$ \frac{A'}{Inn(G)}=\langle \alpha_{1}Inn(G), \ldots, \alpha_{nl}Inn(G) \rangle = \langle \eta_{1}Inn(G) ,\ldots ,\eta_{d_{1}}Inn(G) \rangle, $$
because of the special rank  of $ A/Inn(G). $ Now let $ \alpha_{i}=\eta_{1}^{\delta_{1}}\ldots \eta_{d_{1}}^{\delta_{d_{1}}}\tau_{y_{i}}, $ in which $ \tau_{y_{i}} $ is inner automorphism induced by $ y_{i}\in G $. Since $ r(G/C_{G}(H))=k $, so there exist $ k_{1}\leq k $ and elements $ x_{1},\ldots ,x_{k_{1}}\in G $ such that
$$ \frac{G_{1}}{C_{G}(H)}=\langle y_{1}C_{G}(H), \ldots, y_{nl}C_{G}(H) \rangle =\langle x_{1}C_{G}(H), \ldots, x_{k_{1}}C_{G}(H) \rangle. $$
Therefore, the function
\begin{align*}
\alpha:\prod _{i=1}^{(k_{1}+d_{1})^{n}}\frac{HZ_{n}(G,A)}{Z_{n}(G)}&\longrightarrow [H,_{n}A] \\
\lbrace h_{i}Z_{n}(G,A)\rbrace_{1\leq i\leq (k_{1}+d_{1})^{n}}&\longmapsto \prod_{i=1}^{(k_{1}+d_{1})^{n}}[h_{i},\beta_{i_{1}},\ldots ,\beta_{i_{n}}]
\end{align*}
is a homomorphism, where $ \beta_{i_{j}}\in \lbrace \tau_{x_{1}}, \ldots, \tau_{x_{k_{1}}}, \eta_{1}, \ldots, \eta_{d_{1}}\rbrace,  1\leq j\leq n$ and $ 1\leq i\leq (k_{1}+d_{1})^{n}$. Clearly $ N\subseteq Im(\alpha) $ and $ r(N)\leq (k_{1}+d_{1})^{n}r\leq (k+d)^{n}r, $ as required.
\end{proof}
 Now, we are ready to present the final key result.
\begin{Theorem C}\label{c}
Let $ G $ be a locally generalized radical group, and let $ p $ be a prime. If $ G/Z_{n}(G,A) $ has section $ p $-rank $ r $ and $ A/Inn(G) $ has special rank $ k, $ then $ \gamma_{n+1}(G,A) $ has finite section $ p $-rank and its section $ p $-rank is bounded above by the following functions:
\begin{enumerate}
\item For $n=1$ 
$$ r_{p}(\gamma_{2}(G,A))\leq \alpha(r)+ rk,$$
in which $\alpha(r)=\frac{13}{2}r^{2}+\frac{5}{2}r^{3}+[\log_{2}r]r^{2}+2r^{2} \lceil \log_{2}r\rceil+r$
\item Otherwise
\begin{center}
$r_{p}(\gamma_{n+1}(G,A)) \leq \beta(r)$
\end{center}
$\beta(r)=\chi_{n+1}(r+k)-\chi_{n+1}(k)+[\log_{2}(n-1)]r^{n+1}+r(\frac{r(5r+3)}{2}+1+k)^{n}+\alpha(r),$

\end{enumerate}
in which $ \lceil l\rceil $ is introduced in Theorem B.
\end{Theorem C}
\begin{proof}
Let $n=1$ and $ Q/\gamma_{2}(G) $ be a Hall $ p' $-subgroup of $ Tor(G/\gamma_{2}(G)). $ Then $ Q $ is a characteristic subgroup of $ G. $ So $$ [\frac{Q}{\gamma_{2}(G)},A]=\frac{[Q,A]\gamma_{2}(G)}{\gamma_{2}(G)}\subseteq \frac{Q}{\gamma_{2}(G)} ,$$ and hence $ r_{p}([Q,A])=r_{p}(\gamma_{2}(G)) .$  If $D=[Q,A]\gamma_{2}(G)$ and $E=G/D$ then, the abelian group $E/Z(E,A)$ has special rank $ r $ by \cite[Theorem 2.10]{2}. Let $ L $ be a local system of all finitely generated subgroups $ l/Inn(G) $ of $ A/Inn(G) $, then 
$$ \lbrace [G,l]/D\vert l/Inn(G)\in L\rbrace $$ 
is a local system for $ [G,A]/D. $ Now we claim that 
$$ r_{p}([G,A]/D)\leq rk. $$
Let $ l/Inn(G) $ be an arbitrary element of $ L .$ Then there exist $ \alpha_{1} ,\ldots ,\alpha_{k}\in A $ such that $ l=\langle \alpha_{1} ,\ldots ,\alpha_{k}, Inn(G) \rangle $. Therefore, the following relations
$$ \frac{E}{C_E(E,\alpha_i)}=\frac{[G,\alpha_i]D}{D}$$
and
$$ \frac{[G,l]}{D}=\frac{[G,\alpha_1]D}{D}\ldots \frac{[G,\alpha_k]D}{D}$$
imply that $ r([G,l]/D)\leq rk. $ On the other hand,
$$ \lbrace[G,l]/D\vert l/Inn(G)\in L\rbrace $$
is a local system for $ [G,A]/D $ such that $ [G,l]/D $ is generated by at most $ rk $-elements, then so is each finitely generated subgroup of $ [G,A]/D .$  Thus the result follows by Theorem A .\par

Now, let $n>1$ and  $ r_{p}(G/Z_{n}(G,A))=r .$ Then by Theorem A  we have
$$ r_{p}(\gamma_{2}(\gamma_{n}(G,A)))\leq \frac{13}{2}r^{2}+\frac{5}{2}r^{3}+[\log_{2}r]r^{2}+2r^{2} \lceil \log_{2}r \rceil+r. $$
Suppose that $ Q/\gamma_{2}(\gamma_{n}(G,A))/Z_{n}(G/\gamma_{2}(\gamma_{n}(G,A)),A) $ is a Hall $ p' $-subgroup of 
$$ Tor(\gamma_{n}(G,A)/\gamma_{2}(\gamma_{n}(G,A))/Z_{n}(G/\gamma_{2}(\gamma_{n}(G,A)),A)). $$
Then Proposition \ref{2.8} implies that $ [Q/\gamma_{2}(\gamma_{n}(G,A)),_{n}A] $ is a $ p' $-subgroup of $ G/\gamma_{2}(\gamma_{n}(G,A)) $. So $ r_{p}([Q,_{n}A])=r_{p}(\gamma_{2}(\gamma_{n}(G,A))) $. Now, by a similar method used in the proof of Theorem B, one can achieve that 
\begin{center}
$r(I/C_I(J)) \leq \frac{r(5r+1)}{2}+1+r,$
\end{center}
 when $F= [Q,_{n}A]\gamma_{2}(\gamma_{n}(G,A))$ and $ I=G/F.$ 

Hence Lemma~\ref{3.9} implies that $$ r([J,_{n}A])\leq r(\frac{r(5r+3)}{2}+1+k)^{n}, $$ when $J=\gamma_{n}(G,A)/F.$ Consequently,
\begin{center}
$ r_{p}(\gamma_{2n}(G,A))\leq r(\frac{r(5r+3)}{2}+1+k)^{n}+\frac{13}{2}r^{2}+\frac{5}{2}r^{3}+[\log_{2}r]r^{2}+2r^{2} \lceil \log_{2}r \rceil+r $.
\end{center}
Let $ T_{2} $ be a Hall $ p' $-subgroup of $ (G/\gamma_{2n}(G,A))/Z_{n}(G/\gamma_{2n}(G,A),A) $, then by  Proposition \ref{2.8}
\begin{center}
 $ r_{p}([T_{2},_{n}A])=r_{p}(\gamma_{2n}(G,A)) $.
 \end{center}
  Now, Let  $B_1=[T_{2},_{n}A]\gamma_{2n}(G,A) $ and $B=G/B_1.$ By \cite[Theorem 2.10]{2}, we conclued that $B/Z_n(B,A)$ has special rank at most $ r ,$ and the result follows by Theorem \ref{Theorem 13}.
\end{proof}



{\footnotesize {\bf Yasaman Taghavi }\; \\ { Department of Pure Mathematics
}, {Ferdowsi University of Mashhad,  P. O. Box 1159-91775, } {Mashhad, Iran.}\\
{\tt Email: yas.taghavi@mail.um.ac.ir}\\

{\footnotesize {\bf Saeed Kayvanfar }\; \\ { Department of Pure Mathematics,
}, {Ferdowsi University of Mashhad,  P. O. Box 1159-91775, } {Mashhad, Iran.}\\
{\tt Email: skayvanf@um.ac.ir}\\

{\footnotesize {\bf Azam Kaheni}\; \\ {Department of
Mathematics}, {University of Birjand, P.O.Box  97175/615,} {Birjand, Iran.}\\
{\tt Email: azamkaheni@birjand.ac.ir}\\

\end{document}